\documentclass[11pt,a4paper]{article}
\usepackage[T1]{fontenc}
\usepackage{lmodern}
\usepackage[margin=24mm,top=22mm,bottom=23mm]{geometry}
\usepackage{amsmath,amssymb,amsthm}
\usepackage{booktabs,microtype,tikz}
\usetikzlibrary{patterns}
\usepackage{enumitem}
\usepackage[font=small,labelfont=bf,labelsep=period]{caption}
\usepackage[unicode,colorlinks=true,linkcolor=black!75!blue,citecolor=black!66!teal,urlcolor=black!66!teal]{hyperref}
\usepackage{bookmark}
\hypersetup{pdftitle={Degree Maximizers near a Staircase in the Partition Graph},
  pdfauthor={Fedor B. Lyudogovskiy},pdfsubject={Maximum-degree partitions near a staircase},
  pdfkeywords={integer partitions, partition graph, maximum degree, staircase partitions, Ferrers diagrams, conjugation}}
\newtheorem{theorem}{Theorem}[section]
\newtheorem{lemma}[theorem]{Lemma}
\newtheorem{corollary}[theorem]{Corollary}
\theoremstyle{definition}
\newtheorem{conjecture}[theorem]{Conjecture}
\newcommand{\M}{\mathcal M}
\newcommand{\X}{\mathcal X}
\newcommand{\abs}[1]{\lvert #1\rvert}
\newcommand{\dist}{D}
\newcommand{\dd}{\mathbin{\triangle}}
\setlist[enumerate,1]{label=\textup{(\roman*)},leftmargin=2em,itemsep=3pt,topsep=4pt}
\definecolor{ink}{HTML}{21383F}
\definecolor{tealcell}{HTML}{22696A}
\definecolor{ochrecell}{HTML}{87542D}
\newcommand{\staircell}[3]{\path[#3] ({#2-1},{1-#1}) rectangle ++(1,-1);}
\tikzset{basecell/.style={draw=ink!65,fill=black!4,line width=.4pt},
 rightcell/.style={draw=ink,preaction={fill=tealcell!15},pattern=north east lines,pattern color=tealcell!95,line width=.45pt},
 lowercell/.style={draw=ink,preaction={fill=ochrecell!13},pattern=dots,pattern color=ochrecell!90!black,line width=.45pt}}
\newcommand{\stairthree}{\foreach \i/\w in {1/3,2/2,3/1}{\foreach \j in {1,...,\w}{\staircell{\i}{\j}{basecell}}}}
\newcommand{\graphpanel}[4]{%
  \begin{scope}[xshift=#1 cm]
    \coordinate (a) at (-.65,.55); \coordinate (b) at (-.65,-.55);
    \coordinate (c) at (.65,.55);  \coordinate (d) at (.65,-.55);
    \coordinate (l) at (-1.70,0);  \coordinate (r) at (1.70,0);
    \draw[ge] (a)--(b)--(d)--(c)--cycle;
    \draw[ge] (a)--(d);
    \draw[ge,preaction={draw=white,line width=3pt}] (b)--(c);
    \ifnum#3=3 \draw[ge] (a)--(l)--(b) (c)--(r)--(d);\fi
    \foreach \v in {a,b,c,d}{\node[diag] at (\v) {};}
    \foreach \v in {l,r}{\node[offdiag] at (\v) {};}
    \node[font=\small] at (0,1.14) {$n=#2,\quad q=#3$};
    \node[font=\footnotesize] at (0,-1.05) {#4};
  \end{scope}}
\title{\vspace{-14pt}\textbf{Degree Maximizers near a Staircase\\in the Partition Graph}}
\author{Fedor B. Lyudogovskiy}
\date{9 December 2026}
\begin{document}
\maketitle
\begin{abstract}
Two partitions of $n$ are adjacent in the partition graph $G_n$ if one Ferrers diagram can be obtained from the other by moving a single cell. Write $n=T_s+q$, where $T_j=j(j+1)/2$, $s\ge1$ and $0\le q\le s$. For fixed $q$, we prove that the vertices of maximum degree induce isomorphic graphs for all admissible $s$. The maximizers correspond bijectively to the ordered pairs $(U,V)$ of partitions of total size $q$ that maximize $d(U)+d(V)$, where $d$ counts distinct part sizes. Conjugation exchanges the two components. If $D(P,Q)$ is the size of the symmetric difference of two diagrams, then maximizers labelled $(U,V)$ and $(W,Z)$ differ in exactly $D(U,W)+D(V,Z)$ cells. A maximizing profile $(a,b)=(d(U),d(V))$ occurs $p_4(q-T_a-T_b)$ times, where $p_4(m)$ counts ordered quadruples of partitions of total size $m$. We also count the maximizers fixed by conjugation. For both $q=3$ and $q=7$, the three nonempty profile classes have sizes $1,4,1$. The six vertices span ten edges for $q=3$ and six for $q=7$.
\end{abstract}

\section{The fixed-offset question}\label{sec:question}
For a partition $\lambda$, let $|\lambda|$ be its size and $[\lambda]=\{(i,j)\in\mathbb Z_{>0}^2:j\le\lambda_i\}$ its Ferrers diagram, with rows numbered from the top. Conjugation $\lambda\mapsto\lambda'$ interchanges rows and columns. Write
\[
  \dist(\lambda,\mu)=\abs{[\lambda]\dd[\mu]}=\sum_{i\ge1}|\lambda_i-\mu_i|,
\]
where missing rows have length zero. In the simple graph $G_n$ two partitions of $n$ are adjacent if $\dist(\lambda,\mu)=2$. For adjacent diagrams, their intersection is the unique common subdiagram of size $n-1$. A move can create a new row. Let $\Delta_n$ be the maximum degree and $\M_n$ the set of vertices attaining it.

Put $T_j=j(j+1)/2$ for $j\ge0$. Every integer $n\ge1$ has a unique expression $n=T_s+q$ with $s\ge1$ and $0\le q\le s$. A partition with $s$ distinct sizes contains the staircase $\delta_s=(s,s-1,\ldots,1)$, so $q$ counts its cells outside $\delta_s$. Earlier work determined $\Delta_n$ and the profiles attaining it \cite{landscape,degree}. For fixed $q$, Problem~7.9 of \cite{degree} asks whether the number of maximizers, the sizes of their profile fibres and the number fixed by conjugation stabilize as $s$ grows. The total count is OEIS A366461 \cite{oeis}. We identify the same labelled graph at every admissible $s$.

To specify the labels, write a partition with $r$ distinct sizes as $(L_1^{m_1},\ldots,L_r^{m_r})$, where $L_1>\cdots>L_r>0$. Put $L_{r+1}=0$ and $g_i=L_i-L_{i+1}$. Its ordered \emph{profile} is $(A,B)$, where $A=\#\{i:g_i>1\}$ and $B=\#\{i:m_i>1\}$. Let $\M_n^{a,b}$ consist of the maximizers of profile $(a,b)$. By \cite[Theorems 2.2, 3.2, 3.7 and 5.3, Proposition 3.1]{degree},
\begin{equation}
 \deg(\lambda)=r(r-1)+A+B,\qquad
 \Delta_{T_s+q}=s(s-1)+\rho(q),\qquad
 \rho(q)=\big\lfloor\sqrt{4q+1}\big\rfloor-1 .\label{eq:degree}
\end{equation}
Every maximizer has $r=s$. The profiles that occur are precisely the pairs of nonnegative integers $(a,b)$ with $a+b=\rho(q)$ and $T_a+T_b\le q$.

For a partition $U$, let $d(U)$ be its number of distinct part sizes. Include the empty partition with $d(\varnothing)=0$ and put $T_0=0$ and $\delta_0=\varnothing$. Define
\begin{equation}
 \X_q=\{(U,V): |U|+|V|=q,\ d(U)+d(V)=\rho(q)\}.
 \label{eq:labels}
\end{equation}
Let $H(q)$ be the simple graph on $\X_q$ in which $(U,V)$ and $(W,Z)$ are adjacent when $\dist(U,W)+\dist(V,Z)=2$. For a positive integer $c$, let $p_c(u)$ count ordered $c$-tuples of partitions of total size $u$. Set $p_c(0)=1$ and $p_c(u)=0$ unless $u$ is a nonnegative integer.

\begin{theorem}[Fixed-offset stability]\label{th:main}
Let $s\ge1$ and $0\le q\le s$ be integers and put $n=T_s+q$.
\begin{enumerate}
\item There is an isomorphism $G_n[\M_n]\cong H(q)$. A vertex labelled $(U,V)$ has profile $(d(U),d(V))$, and its conjugate has label $(V,U)$.
\item For nonnegative integers $a,b$ with $a+b=\rho(q)$,
\begin{equation}
 \abs{\M_n^{a,b}}=p_4(q-T_a-T_b),\qquad
 \abs{\M_n}=\sum_{a+b=\rho(q)}p_4(q-T_a-T_b),
 \label{eq:fibres}
\end{equation}
where the sum is over ordered pairs of nonnegative integers. All other profiles have empty fibres.
\item If $\rho(q)$ is odd, $\M_n$ has no self-conjugate member. If $\rho(q)=2k$, the number of self-conjugate members is $p_2(q/2-T_k)$.
\end{enumerate}
\end{theorem}
At $q=0$ the theorem gives the single vertex $\delta_s$. In the graph assertion the same pair label can be used at every admissible $s$, so the isomorphism between two staircase sizes is specified vertex by vertex.

\section{The two additions to a staircase}\label{sec:coordinates}
Each distinct row length gives one removable corner. Briand \cite[Theorems 1 and 2, Lemma 8 on p.~167]{briand} parametrized diagrams with $s$ corners avoiding $\delta_{s+1}$ by pairs $(\alpha,\beta)$ whose lengths sum to at most $s$. At size $T_s+q$, $0\le q\le s$, all pairs of weight $q$ qualify. We describe the bijection in coordinates that record the degree profile.

\begin{lemma}[Staircase coordinates]\label{lem:coordinates}
For $s\ge0$ and $0\le q\le s$, the partitions of $T_s+q$ with $s$ distinct part sizes are in bijection with the ordered pairs $(U,V)$ of total size $q$. The profile and conjugation in these coordinates are $(d(U),d(V))$ and $(U,V)\mapsto(V,U)$.
\end{lemma}
\begin{proof}
Put $x_j=g_j-1$ and $y_i=m_i-1$. Use $x_j$ copies of $j$ in $U$ and $y_i$ copies of $s+1-i$ in $V$. Since $L_i=s+1-i+\sum_{j\ge i}x_j$, expansion of $\sum_i m_iL_i$ gives
\begin{equation}
 q=\sum_{j=1}^s jx_j+\sum_{i=1}^s(s+1-i)y_i
      +\sum_{1\le i\le j\le s}y_i x_j .\label{eq:cross}
\end{equation}
For $i\le j$, a nonzero $y_i x_j$ requires parts $j$ in $U$ and $s+1-i$ in $V$, together weighing at least $s+1$. The linear sums in \eqref{eq:cross} total at most $q\le s$, so every product vanishes and $|U|+|V|=q$. Conversely, in a pair of weight $q\le s$ these two parts cannot occur together. All parts are at most $s$, and their multiplicities recover $g_j=1+x_j$ and $m_i=1+y_i$, giving a unique partition $\lambda_s(U,V)$ of size $T_s+q$ by \eqref{eq:cross}.

Thus $d(U)=\#\{j:x_j>0\}=A$ and $d(V)=\#\{i:y_i>0\}=B$. Under transposition the gaps in the new diagram are $m_s,\ldots,m_1$, and its multiplicities are $g_s,\ldots,g_1$. This exchanges the components. Empty lists give the assertion when $s=0$.
\end{proof}

With $\sqcup$ denoting sorted multiset union of rows and $+$ rowwise addition with zero padding, the inverse is
\begin{equation}
       \lambda_s(U,V)=(\delta_s\sqcup V)+U'.\label{eq:inverse}
\end{equation}
Indeed, if $M_U,M_V$ are the largest parts of $U,V$ (zero for the empty partition), then $M_U+M_V\le q\le s$. All staircase rows of index at most $M_U$ have length greater than $M_V$. They keep their positions when the rows of $V$ are inserted, so the subsequent addition of $U'$ widens precisely these top rows by $U'_i=\sum_{j\ge i}x_j$. The inserted rows give the multiplicities $1+y_i$ at the lower sizes. Equation~\eqref{eq:inverse} is Briand's map with his input $(\alpha,\beta)=(U',V')$.

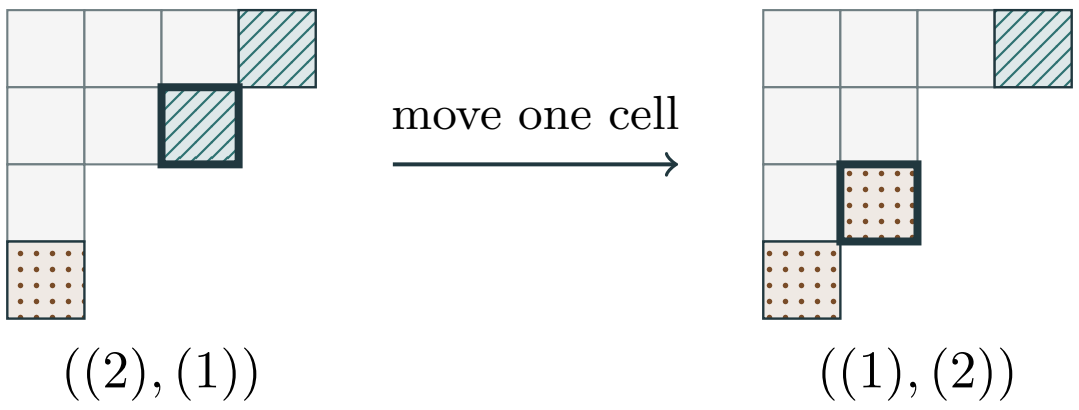
\begin{figure}[htbp]
\centering
\begin{tikzpicture}[x=.51cm,y=.51cm]
  \begin{scope}
    \stairthree
    \staircell{1}{4}{rightcell}\staircell{2}{3}{rightcell}\staircell{4}{1}{lowercell}
    \staircell{2}{3}{draw=ink,line width=1.5pt}
    \node[font=\small] at (2,-4.72) {$((2),(1))$};
  \end{scope}
  \draw[->,line width=.75pt,ink] (5.0,-2)--(8.7,-2);
  \node[font=\footnotesize] at (6.85,-1.33) {move one cell};
  \begin{scope}[xshift=5cm]
    \stairthree
    \staircell{1}{4}{rightcell}\staircell{3}{2}{lowercell}\staircell{4}{1}{lowercell}
    \staircell{3}{2}{draw=ink,line width=1.5pt}
    \node[font=\small] at (2,-4.72) {$((1),(2))$};
  \end{scope}
\end{tikzpicture}
\caption{An edge at the endpoint $s=q=3$. The unmarked cells form $\delta_3$. Hatching records the contribution of $U$ and dots the contribution of $V$. The outlined cell moves from $(2,3)$ to $(3,2)$, taking $(4,3,1,1)$ to $(4,2,2,1)$. The labels below the diagrams give $(U,V)$.}\label{fig:staircase}
\end{figure}

In the left diagram of Figure~\ref{fig:staircase}, the gaps are $(1,2,1)$ and the multiplicities are $(1,1,2)$, giving $U=(2)$ and $V=(1)$. Every maximizer has $s$ distinct sizes by \cite[Proposition 3.1 and Theorem 3.2]{degree}. At this support size, \eqref{eq:degree} gives degree $s(s-1)+d(U)+d(V)$, equal to $\Delta_{T_s+q}$ exactly for $(U,V)\in\X_q$. Hence $\lambda_s$ maps $\X_q$ bijectively onto $\M_{T_s+q}$.

\section{Counting the profile fibres}\label{sec:counts}
For a total of $t$ distinct sizes across two components, the smallest possible weight is
\begin{equation}
 w(t)=\min_{a+b=t}(T_a+T_b),\qquad
 w(2k)=k(k+1),\quad w(2k+1)=(k+1)^2\quad(k\ge0).\label{eq:cost}
\end{equation}
If $a\ge b+2$, replacing $(a,b)$ by $(a-1,b+1)$ lowers the cost by $a-b-1$. This gives the balanced minima in \eqref{eq:cost}, and the largest $t$ with $w(t)\le q$ is $\rho(q)$.

\begin{lemma}[Residual weight]\label{lem:residual}
Suppose $a+b=\rho(q)$ and $u=q-T_a-T_b\ge0$. Then $u\le\min(a,b)$. The pairs in $\X_q$ of profile $(a,b)$ are in bijection with the ordered quadruples of partitions of total size $u$.
\end{lemma}
\begin{proof}
The profiles $(a+1,b)$ and $(a,b+1)$ each require weight greater than $q$, since their coordinate sum is $\rho(q)+1$. Thus $u<a+1$ and $u<b+1$. In a pair of profile $(a,b)$ write $|U|=T_a+i$ and $|V|=T_b+u-i$ with $0\le i\le u$. Apply Lemma~\ref{lem:coordinates} to $U$ with staircase size $a$ and residual weight $i\le a$, and to $V$ with staircase size $b$ and residual weight $u-i\le b$. Concatenating the two ordered pairs gives the quadruple. Conversely, the total size of its first two entries determines $i$, and the two inverse staircase maps recover $U$ and $V$.
\end{proof}

\noindent\emph{Proof of Theorem~\ref{th:main}\textup{(ii)--(iii)}.}
Lemma~\ref{lem:residual} gives \eqref{eq:fibres}. A negative residual weight means that even the two minimal staircases cost more than $q$. By Lemma~\ref{lem:coordinates}, a maximizer is self-conjugate exactly when $U=V$. This forces an even profile sum $2k$ and $|U|=q/2$. When $q$ is even, $U$ has $k$ distinct part sizes and residual weight $q/2-T_k$. The inequalities $w(2k)\le q<w(2k+1)$ give $0\le q/2-T_k\le k$, so another application of Lemma~\ref{lem:coordinates} gives $p_2(q/2-T_k)$. For odd $q$ the argument of $p_2$ is a half-integer and its value is zero.\hfill$\square$

\newpage
\begin{corollary}[Counts at a fixed position in an interval]\label{cor:position}
For $k\ge1$ the following two rows cover every $q\ge1$. Within either row the number of maximizers depends only on $h$.
\[
\begin{array}{c@{\quad}c@{\quad}c@{\quad}c}
 q & \text{range} & \abs{\M_{T_s+q}} & \text{self-conjugate}\\[3pt]
 k^2+h & 0\le h<k & \displaystyle\sum_{j\in\mathbb Z}p_4\big(h-j(j+1)\big)&0\\[6pt]
 k(k+1)+h & 0\le h\le k & \displaystyle\sum_{j\in\mathbb Z}p_4(h-j^2)&p_2(h/2).
\end{array}
\]
\end{corollary}
\begin{proof}
On the square interval the profile sum is $2k-1$. Setting $(a,b)=(k+j,k-1-j)$ gives $T_a+T_b=k^2+j(j+1)$. On the product interval the sum is $2k$ and $(a,b)=(k+j,k-j)$ gives $T_a+T_b=k(k+1)+j^2$. A term with a negative profile coordinate would have $j(j+1)\ge k(k+1)>h$ in the first sum or $j^2\ge(k+1)^2>h$ in the second. Hence extending the sums to all integers adds only zeros. Theorem~\ref{th:main} gives the stated counts.
\end{proof}

For example, $q=8=2\cdot3+2$. The three fibres, in order $(3,1),(2,2),(1,3)$, have sizes $p_4(1),p_4(2),p_4(1)$, or $4,14,4$. For $p_4(2)$, the two cells can lie together in one component in $4\cdot2$ ways or separately in two components in $\binom42$ ways. Two of the 22 maximizers are self-conjugate. These numbers appeared in \cite[Observation 7.6]{degree} for $T_s+8\le63$. They now follow for every $s\ge8$.

\section{Symmetric differences at the first admissible staircase}\label{sec:metric}
Equation~\eqref{eq:inverse} separates the two additions within one diagram. To compare two maximizers we must also keep the upper addition of each disjoint from the lower addition of the other.

\begin{lemma}[Largest part of a maximizing pair]\label{lem:largest}
Let $q\ge1$ and $(U,V)\in\X_q$. Every part $m$ in either component satisfies $2m\le q+1$.
\end{lemma}
\begin{proof}
Put $t=\rho(q)\ge1$. Removing one occurrence of $m$ leaves a pair with distinct-size sum at least $t-1$, so $q-m\ge w(t-1)$. Since $q<w(t+1)$, \eqref{eq:cost} gives $m\le q-w(t-1)<w(t+1)-w(t-1)=t+1$. Thus $m\le t$. Also $w(t-1)\ge t-1$, since $T_a+T_b\ge a+b$ for all $a,b\ge0$. Hence $q-m\ge w(t-1)\ge t-1\ge m-1$, which gives $2m\le q+1$.
\end{proof}

\begin{lemma}[Symmetric differences of the two additions]\label{lem:metric}
For $s\ge1$, $0\le q\le s$ and any $(U,V),(W,Z)\in\X_q$,
\begin{equation}
 \dist\big(\lambda_s(U,V),\lambda_s(W,Z)\big)
 =\dist(U,W)+\dist(V,Z).\label{eq:metric}
\end{equation}
\end{lemma}
\begin{proof}
For a partition $P$ with largest part $M_P\le s$ (zero for the empty partition), put
\[
 R_s(P)=\{(i,s+1-i+\ell):1\le i\le s,\ 1\le \ell\le P'_i\}.
\]
Each cell $(i,j)\in R_s(P)$ satisfies $i\le M_P$ and $i+j\ge s+2$, so it lies outside $[\delta_s]$. Thus for any such $P,Q$, with $\mathsf T$ denoting transposition of cells,
\[
 (i,j)\in R_s(P)\cap R_s(Q)^{\mathsf T}
 \quad\Longrightarrow\quad s+2\le i+j\le M_P+M_Q .
\]
Counting rows of length at least $j$ gives $(\delta_s\sqcup V)'=\delta_s+V'$, so inserting $V$ adds $R_s(V)^{\mathsf T}$. Since $M_U+M_V\le q\le s$, the first $M_U$ staircase rows are longer than $M_V$. They keep their positions, and \eqref{eq:inverse} appends $R_s(U)$ to those rows. The cell bound with $(P,Q)=(U,V)$ makes the additions disjoint, giving
\[
 [\lambda_s(U,V)]=[\delta_s]\ \dot\cup\ R_s(U)\ \dot\cup\ R_s(V)^{\mathsf T}.
\]
For $q=0$ all additions are empty. For $q>0$, Lemma~\ref{lem:largest} gives $\max(M_U+M_Z,M_W+M_V)\le q+1\le s+1$. The cell bound applied to $(U,Z)$ and $(W,V)$ excludes both cross-intersections, even at $s=q$. For arbitrary pairs of weight $q$ the weaker bound $2q$ suffices when $s\ge2q-1$.

After cancellation of the common staircase, the symmetric difference splits into the differences of two upper and two lower additions. In row $i$ the upper additions start in the same column, and their lengths are $U'_i$ and $W'_i$. Their difference has size $\sum_i|U'_i-W'_i|=\dist(U,W)$, since transposition preserves symmetric difference. Transposing the lower additions gives the second term.
\end{proof}

\noindent\emph{Proof of Theorem~\ref{th:main}\textup{(i)}.}
Section~\ref{sec:coordinates} gives the bijection with the stated profiles and conjugates. The images of $(U,V)$ and $(W,Z)$ are adjacent exactly when their symmetric difference has size two. By \eqref{eq:metric} this is equivalent to $\dist(U,W)+\dist(V,Z)=2$, the edge condition in $H(q)$.\hfill$\square$

The restriction to maximizing pairs matters even for $s=q=2$. In the full two-corner stratum the pairs $((2),\varnothing)$ and $(\varnothing,(2))$ give $(3,2)$ and $(2,2,1)$. These diagrams differ in two cells, whereas the sum of the coordinate differences is four. The additions from the two pairs share the cell $(2,2)$. Their profile sums are one and $\rho(2)=2$.

\section{Six vertices at three levels}\label{sec:examples}
The levels $31=T_7+3$ and $39=T_8+3$ both give $H(3)$. Adding a cell to either entry of $((1),(1))$ gives all four vertices of profile $(1,1)$. Any two of these extensions have total symmetric difference two, so they span a $K_4$. From $((2,1),\varnothing)$ a move to this fibre leaves $(2)$ or $(1,1)$ in the first component and creates $(1)$ in the second. Its conjugate meets the other two vertices. The two outer vertices have total symmetric difference six, giving $6+2+2=10$ edges in all.

At $35=T_7+7$, the three one-cell extensions of $\delta_2=(2,1)$ are $(3,1)$, $(2,2)$ and $(2,1,1)$. The first and third retain two distinct sizes. Using either extension in either component of $(\delta_2,\delta_2)$ gives the four vertices of profile $(2,2)$. They again span a $K_4$. The other two maximizing labels are $(\delta_3,(1))$ and $((1),\delta_3)$. Their component weights are $(6,1)$ and $(1,6)$, compared with $(4,3)$ or $(3,4)$ at the central vertices. A single move changes a component weight by at most one, so both outer vertices are isolated.

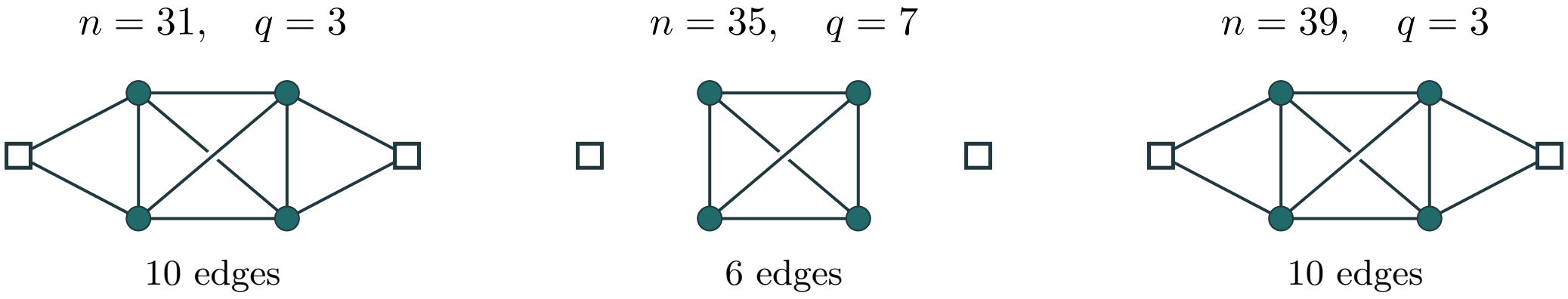
\begin{figure}[htbp]
\centering
\begin{tikzpicture}[ge/.style={draw=ink,line width=.75pt},
 diag/.style={circle,draw=ink,fill=tealcell,inner sep=0pt,minimum size=6pt},
 offdiag/.style={rectangle,draw=ink,line width=.95pt,fill=white,inner sep=0pt,minimum size=6pt}]
 \graphpanel{0}{31}{3}{10 edges}
 \graphpanel{5.00}{35}{7}{6 edges}
 \graphpanel{10.00}{39}{3}{10 edges}
\end{tikzpicture}
\caption{The induced graphs on $\M_{31}$, $\M_{35}$ and $\M_{39}$ in a common layout. Circles have profile $(1,1)$ for $q=3$ and $(2,2)$ for $q=7$. At the upper and lower left circles a cell is added to the first component in its top row and in a new row, respectively. Reflection across the vertical axis of each panel exchanges the components. Squares have $a\ne b$. The diagonal edges cross without a vertex.}\label{fig:three}
\end{figure}

For comparison with the ambient graph, let $B_1(n)$ count edges of $G_n$ from $\M_n$ to vertices of degree $\Delta_n-1$, counted once at the maximizing endpoint. At $n=31,35,39$ the maximum degrees are $44,46,58$ and the corresponding $B_1(n)$ are $8,76,8$. The edges counted by $B_1$ lie outside the graphs in Figure~\ref{fig:three}.

\paragraph{Verification of the fixed-offset model.}
For $1\le n\le46$ the accompanying Python script \texttt{staircase-maximizers.py} enumerates all partitions in weakly decreasing row order. It computes the degree of $\lambda$ by summing $d(\nu)$ over its one-cell predecessors $\nu$. Each $\nu$ has $d(\nu)+1$ extensions including $\lambda$, and two adjacent diagrams share exactly one predecessor, their intersection. The resulting sets of maximizers agree with the predicted sets. Enumerating neighbours at the three illustrated levels also gives the stated values of $B_1$.

For $1\le n\le990$ the program reconstructs $31\,388$ predicted vertices in total. At each level it checks their profiles, conjugation and all three counts in Theorem~\ref{th:main}. It computes the induced edges twice, first from the common predecessors of the reconstructed diagrams and then by deleting a cell in one component of the pair labels. The edge sets agree. At $s=q$ for $1\le q\le14$, it also checks \eqref{eq:metric} for every pair of predicted vertices. The exhaustive test of ambient levels ends at $n=46$.

\section{Changing the offset}\label{sec:changing}
In the proof of Corollary~\ref{cor:position}, the size of the profile class indexed by $j$ depends only on $j$, the position $h$ and the interval family. The offsets $3=1\cdot2+1$ and $7=2\cdot3+1$ both have $h=1$ in the product family. Figure~\ref{fig:three} shows how their edge sets differ. For integer indices $k\ge1$ and $h$ in the ranges of Corollary~\ref{cor:position}, write
\[
 e_{\square}(k,h)=\abs{E(H(k^2+h))},\qquad
 e_{\rm p}(k,h)=\abs{E(H(k(k+1)+h))}.
\]
\begin{conjecture}\label{conj:change}
Fix $h\ge0$. The graphs $H(k^2+h)$ are mutually isomorphic for $k\ge h+2$, and the graphs $H(k(k+1)+h)$ are mutually isomorphic for $k\ge h+1$. The edge counts at the end of the shortest admissible interval satisfy
\begin{align*}
 e_{\square}(h+1,h)-e_{\square}(h+2,h)&=2h^2+h+1 &&(h\ge0),\\
 e_{\rm p}(h,h)-e_{\rm p}(h+1,h)&=4h^2-2h+2 &&(h\ge1).
\end{align*}
\end{conjecture}

To compare different offsets we label each vertex by $(j,P_1,P_2,P_3,P_4)$, with $j$ from Corollary~\ref{cor:position} and the ordered quadruple from Lemma~\ref{lem:residual}. Within the proposed stable ranges the labelled edge sets agree for $0\le h\le6$ and $k\le13$. The edge-count differences were checked over $0\le h\le10$ in the square family and $1\le h\le10$ in the product family. For $7\le h\le10$ the computation sums $\binom{c}{2}$ over all predecessors, where $c$ is the number of candidate pairs extending a given predecessor. Table~\ref{tab:edges} gives the first cases. Both the predicted isomorphisms and the quadratic edge differences in Conjecture~\ref{conj:change} remain open.

\begin{table}[htbp]
\centering\small
\begin{tabular}{r r r r r}
\toprule
 & \multicolumn{2}{c}{Square intervals} & \multicolumn{2}{c}{Product intervals}\\
\cmidrule(lr){2-3}\cmidrule(lr){4-5}
 $h$ & $k=h+1$ & $k=h+2$ & $k=h$ & $k=h+1$\\
\midrule
 0 & 1 & 0 & \textemdash & 0\\
 1 & 16 & 12 & 10 & 6\\
 2 & 91 & 80 & 66 & 52\\
 3 & 374 & 352 & 282 & 250\\
 4 & 1285 & 1248 & 982 & 924\\
\bottomrule
\end{tabular}
\caption{Edge counts in $H(q)$ for the first two intervals compared in Conjecture~\ref{conj:change}. At $h=0$ the product family begins at $k=1$.}\label{tab:edges}
\end{table}

\section*{Acknowledgements}
\addcontentsline{toc}{section}{Acknowledgements}
The author acknowledges the use of ChatGPT (OpenAI) for mathematical discussion, preparation and testing of the computations, and drafting and editing the manuscript. DeepSeek provided comments on the proof of Theorem~\ref{th:main}\textup{(i)}. The author takes responsibility for the mathematical content and the final text.

\end{document}